\documentclass[12pt]{article}
\usepackage[T1]{fontenc}
\usepackage{pgf}
\usepackage[latin1]{inputenc}
\usepackage[english]{babel}
\usepackage{amsthm,amsmath,enumerate}
\usepackage{amssymb}
\usepackage{amscd}
\usepackage{tabularx}
\usepackage{vmargin}
\usepackage{url}
\usepackage{color}
\usepackage{xcolor}
\usepackage[usenames,dvipsnames]{pstricks}
\usepackage{epsfig}
\usepackage{pst-grad} 
\usepackage{pst-plot} 
\usepackage{epsfig}
\usepackage{subfigure}
\usepackage{lineno,authblk}

\newtheorem{theorem}{Theorem}[section]
\newtheorem{lemma}[theorem]{Lemma}
\newtheorem{conjecture}[theorem]{Conjecture}

\newtheorem{corollary}[theorem]{Corollary}

\title{$2$-quasi-bisections of subcubic graphs}
\author[1]{Rong-Xia Hao}
\author[1]{Yilun Luo}
\author[2]{Edita M\'{a}\v{c}ajov\'{a}}

\affil[1]{{\small School of Mathematics and Statistics, Beijing Jiaotong University, Beijing 100044, P.R. China. Emails: rxhao@bjtu.edu.cn (R.-X. Hao), 23111519@bjtu.edu.cn (Y. Luo)}}
\affil[2]{{\small Department of Computer Science, Comenius University, 842 48 Bratislava, Slovakia. Email: macajova@dcs.fmph.uniba.sk (E. M\'{a}\v{c}ajov\'{a})}}
\date{}
\begin{document}
\maketitle

\begin{abstract}
A $2$-quasi-bisection of a graph is a vertex $2$-colouring in which the colour
classes differ in size by at most two and every monochromatic component
has at most two vertices. We prove that every  subcubic graph admits a $2$-quasi-bisection, thereby establishing a conjecture of
Ban and Linial for cubic graphs. 
\end{abstract}

\section{Introduction}
Let $G$ be a cubic graph and let $\varphi$ be a vertex $2$-colouring of $G$. The $2$-colouring $\varphi$ is called a \emph{$2$-bisection} if the two colour classes have the same size and each monochromatic component has at most two vertices.

It is not difficult to check that the Petersen graph has no $2$-bisection. On the other hand, the following conjecture asserts that it is the only $2$-edge-connected cubic graph of this kind. 

\begin{conjecture}[Ban and Linial \cite{BL}] The Petersen graph is the only $2$-edge-connected cubic graph with no $2$-bisection.
\end{conjecture}

If a cubic graph has a proper $3$-edge-colouring, then it also has a $2$-factor consisting of even circuits. If we colour vertices of all even circuits alternately with the two colours, then each vertex has at least two neighbours of different colour, therefore we get a bisection of the graph. Therefore the interesting cases for the above conjecture are \emph{snarks} -- cubic graphs with no proper $3$-edge-colouring. The conjecture has been verified for claw-free cubic graphs \cite{AGLMclaw}, cycle permutation graphs different from the Petersen graph \cite{AGLMisomorphic}, for treelike snarks \cite{Zerafa}, and several families of Halin snarks \cite{LHLL}.

A \emph{$2$-quasi-bisection} of a graph is a vertex $2$-colouring in which the two colour classes differ in size by at most two and every monochromatic component has at most two vertices.
Esperet, Mazzuoccolo, and Tarsi \cite{EMT} constructed an infinite family of cubic graphs with bridges and no perfect matching such that none of these graphs admits a $2$-bisection, yet each admits a $2$-quasi-bisection. These examples thus support the following conjecture, which Ban and Linial~\cite{BL} had posed earlier in terms of external partitions (see~\cite[Conjecture~10]{EMT} for the equivalent colouring formulation).

\begin{conjecture} Every cubic graph admits a $2$-quasi-bisection.
\end{conjecture}

Liu, Hao, Luo, and Zhang \cite{LHLZ} proved that all bridgeless cubic graphs
with oddness~2, that is, for which the minimum number of odd circuits in a $2$-factor is two, have a $2$-quasi-bisection. DeVos and Nurse \cite{DN} confirmed the existence of a $2$-quasi-bisection for any cubic graph $G$ that can be decomposed into a cycle and a tree, and whenever $G$ has a cubic tree $T$ for which $G-E(T)$ is bipartite.

\medskip

 In this paper, we prove that every finite simple subcubic graph of even order admits a $2$-quasi-bisection. While writing up our proof, we have learnt that Mamleev and Shapko had obtained the same result in their preprint \cite{MamleevShapko2026}. They present a mathematical proof together with a Lean formalisation, and report that they used AI tools to explore proof strategies and develop arguments, which they subsequently verified by hand. The proof that we present here is shorter, human written, and simpler than the one provided by Mamleev and Shapko and, in fact, it yields a slightly stronger result. We prove that consecutive attainable black class sizes differ by at most two in every finite simple
subcubic graph. In particular, every such graph admits a 2-quasi-bisection, and for graphs of odd
order the two classes can be chosen to differ in size by exactly one.

\section{Notation and strategy}
A graph is called \emph{subcubic} if its maximum degree is at most three. Let $G$ be a subcubic graph. A vertex colouring $V(G)\rightarrow\{bl,wh\}$ is called \emph{valid} if every monochromatic component has at most two vertices; the colours are called \emph{black} and \emph{white}. We describe a procedure for transforming a $2$-colouring $\varphi:V(G)\rightarrow\{bl,wh\}$ into a valid colouring of $G$. Let $v$ be a vertex of $G$ that has the same colour as at least two of its neighbours. We create a new colouring of $G$ by changing the colour of $v$ and keeping all other colours. This is called a \emph{flip} at $v$. We repeat this procedure until there is no vertex eligible for flipping, that is until there exists no monochromatic path on three vertices. Observe that each flip decreases the number of monochromatic edges -- at least two originally monochromatic edges become bichromatic and at most one originally bichromatic edge becomes monochromatic. This implies that after finitely many flips we eventually arrive at a colouring where no more flips are allowed, in other words,  at a valid colouring, say $\psi$. We say that $\psi$ is a \emph{terminal} colouring of $\varphi$.

It is not difficult to see that a $2$-colouring of $G$ can have multiple terminal colourings. 

Let $b(\alpha)$ denote the number of black vertices of a $2$-colouring $\alpha$. Let $$\mathcal{S}_B(G)=\{b(\psi)| \psi\mathrm{\ is\ a\ valid\ colouring\ of\ }G\}.$$
The set $\mathcal{S}_B(G)$ is called the \emph{black spectrum} of $G$. We will show the following theorem.

\begin{theorem}\label{thm:black_spectrum} Let $G$ be a subcubic graph. If $b_1<b_2<\ldots<b_k$ are the elements of $\mathcal{S}_B(G)$, then $b_{i+1}-b_i\le2$ for each $i\in\{1,2,\ldots,k-1\}$. 
\end{theorem}

With each $q\in\mathcal{S}_B(G)$ we also have $n-q\in \mathcal{S}_B(G)$, where $n$ is the number of vertices of $G$. If $G$ has an even number of vertices, then either $n/2$ belongs to $\mathcal{S}_B(G)$ or both $n/2-1$ and $n/2+1$ do. If, on the other hand, $n$ is odd, then both numbers $(n-1)/2$ and $(n+1)/2$ must belong to $\mathcal{S}_B(G)$. We have the following corollary of the previous theorem.

\begin{corollary} Each subcubic graph admits a $2$-quasi-bisection.
\end{corollary}

\section{Proof of Theorem~\ref{thm:black_spectrum}}
Here we prove Theorem~\ref{thm:black_spectrum}. We first bound the number of black vertices in a terminal colouring using an edge set whose deletion makes the initial colouring valid.

\begin{lemma}\label{lemma:bound}
Let $\varphi$ be a $2$-colouring of a subcubic graph $G$. Let $M\subseteq E(G)$ be a set of monochromatic edges of $G$, the removal of which leads to a graph with no monochromatic components of size greater than $2$. Let $M=M_B\mathbin{\dot{\cup}} M_W$, where $M_B$ and $M_W$ are the sets of monochromatic black and monochromatic white edges of $M$, respectively. Then for every terminal colouring $\psi$ of $\varphi$, it holds that $$b(\varphi)-|M_B|\le b(\psi)\le b(\varphi)+|M_W|.$$
\end{lemma}

\begin{proof}
We proceed by induction on the number of flips when transforming $\varphi$ to $\psi$. If there are no flips, that is $\varphi=\psi$, the inequality clearly holds. Now let $\varphi$ be transformed to $\psi$ in at least one flip, and let $\varphi'$ be the colouring after performing the first flip by flipping at a vertex $v$. 

First assume that $v$ was black. Remove the monochromatic black edges incident with $v$  from $M_B$ to create a set of edges $M_B'$. Since $v$ was eligible for flipping, we have $|M_B'|\le |M_B|-1$. If by flipping at $v$ a monochromatic white edge $e$ is created let $M_W'=M_W\cup \{e\}$. Otherwise, let $M_W'=M_W$; we have $|M_W'|\le |M_W|+1$. Clearly the removal of the set $M'=M_B'\mathbin{\dot{\cup}} M_W'$ from $G$ coloured by $\varphi'$ leaves no monochromatic components of size more than 2 and the sequence transforming $\varphi'$ to $\psi$ is shorter than that transforming $\varphi$ to $\psi$. By the induction hypothesis, we have $b(\varphi')-|M_B'|\le b(\psi)\le b(\varphi')+|M_W'|$. Since $b(\varphi')=b(\varphi)-1$, we have the desired inequality $b(\varphi)-|M_B|\le b(\psi)\le b(\varphi)+|M_W|$. Similarly, if $v$ was white,  create $M_W'$ by the removal of the monochromatic white edges incident with $v$ in $\varphi$ from $M_W$ and add no edge or one monochromatic black edge to $M_B$ to create $M_B'$. Then we have $b(\varphi')=b(\varphi)+1$, $|M_B'|\le |M_B|+1$, and $|M_W'|\le|M_W|-1$. The induction statement follows. This finishes the proof of the lemma. 
\end{proof}

\medskip

By $\alpha^{v_1,v_2,\ldots,v_k}$ we denote the colouring derived from $\alpha$ by sequentially performing flips at $v_1,v_2,\ldots,v_k$ in this order (we require that at each step, the flipped vertex is eligible for a flip). 

\bigskip

\begin{proof}[Proof of Theorem~\ref{thm:black_spectrum}.]

Suppose to the contrary that $\ell,h\in\mathcal{S}_B(G)$, $h-\ell>2$ and there is no element $r$ of $\mathcal{S}_B(G)$ such that $\ell<r<h$. We define $L$ as the set of valid $2$-colourings of $G$ whose number of black vertices is at most $\ell$ and $H$ as the set of valid $2$-colourings of $G$ whose number of black vertices is at least $h$. The sets $L$ and $H$, called \emph{classes}, partition the set of valid $2$-colourings of $G$.\\[2mm]
\noindent\emph{Claim 1}. Let $uv$ be an edge of $G$. If two 2-colourings $\alpha$ and $\beta$ coincide on $G-\{u,v\}$, then they have terminal colourings $\alpha'$ and $\beta'$, respectively, such that $|b(\alpha')-b(\beta')|\le2$.\\[1mm]
\noindent\emph{Proof of Claim 1}. Let $G_0=G-\{u,v\}$. The colourings $\alpha$ and $\beta$ coincide on $G_0$. We flip the vertices in $G_0$ using vertices eligible in $G_0$ until no vertex of $G_0$ is eligible in the induced subgraph -- we make changes in parallel in both $\alpha$ and $\beta$. Then we flip the vertices $u$ and $v$ separately in both colourings as long as a flip is possible. Let the resulting two colourings be $\xi_\alpha$ and $\xi_\beta$ -- these two colourings coincide on $G_0$ and possibly differ on $u$ and $v$. Note that $\xi_\alpha$ and $\xi_\beta$ need not be terminal -- some of the neighbours of $u$ and $v$ in $G_0$ can be eligible for a flip. Let $s$ denote the number of black vertices of $G_0$ in the two colourings. Let $\xi$ be one of the colourings $\xi_\alpha$ and $\xi_\beta$. If in $\xi$ both $u$ and $v$ are of the same colour, then their neighbours in $G_0$ are of different colour. Otherwise, we would flip at $u$ or $v$. In such a case $\xi$ is a terminal colouring and $b(\xi)=s$ (if the two vertices are white) or $b(\xi)=s+2$ (if the two vertices are black). If exactly one of the vertices $u$ and $v$, say $u$, is black, it has at most one black neighbour in $G_0$, because otherwise we would flip it. Similarly $v$ has at most one white neighbour. As the neighbours of $u$ and $v$ in $G_0$ are the only vertices possibly eligible for a flip, we have that the removal of (at most) one monochromatic black and one monochromatic white edge from $G$ gives a graph with no monochromatic components with more than two vertices. Since $b(\xi)=s+1$, Lemma~\ref{lemma:bound} implies that there exists a terminal colouring of $\xi$ with at least $s$ and at most $s+2$ black vertices. Therefore there exist two terminal colourings such that $|b(\alpha')-b(\beta')|\le2$. This finishes the proof of Claim 1.

\bigskip

\noindent\emph{Claim 2}. For every $2$-colouring $\varphi$ of $G$, all terminal colourings reachable from $\varphi$ belong to the same one of the two classes $L$ and $H$.\\[1mm]
\noindent\emph{Proof of Claim 2}. We proceed by induction on the number of monochromatic edges. All 2-colourings of $G$ form a partially ordered set in which colouring $\alpha$ is smaller than a colouring $\beta$ if $\alpha$ can be obtained from $\beta$ after finitely many flips (possibly zero). As the basis of induction we take colourings with no eligible flips. Such colourings have only one terminal colouring, and for these colourings the claim clearly holds. 
Assume now that a 2-colouring $\varphi$ has at least one vertex eligible for flipping. For the sake of contradiction assume that $\varphi$ has two terminal colourings, say $\psi_u$ and $\psi_v$ where $b(\psi_u)\in L$ and $b(\psi_v)\in H$. 

Assume that $\psi_u=\varphi^{u_1,u_2,\ldots,u_z}$ and $\psi_v=\varphi^{v_1,v_2,\ldots,v_k}$. If $u_1=v_1$ then the colourings $\varphi^{u_1}$ and $\varphi^{v_1}$ coincide. Moreover they have fewer monochromatic edges than $\varphi$, so by the induction hypothesis all their terminal colourings belong to the same class $S\in\{L,H\}$, so both $\psi_u$ and $\psi_v$ belong to $S$. Assume therefore that $u_1\neq v_1$. First we deal with the case that $u_1$ and $v_1$ are not adjacent.

Consider the colouring $\varphi^{v_1}$. Since it has fewer monochromatic edges than $\varphi$, all terminal colourings of $\varphi^{v_1}$ are in one of $L$ or $H$, say in $S\in\{L,H\}$. Therefore also all terminal colourings of $\varphi^{v_1, u_1}$ are in $S$. Similarly, all terminal colourings of $\varphi^{u_1}$ are in $R\in\{L,H\}$ which implies that all terminal colourings of $\varphi^{u_1,v_1}$ are in $R$. But since $v_1$ and $u_1$ are not adjacent, we have $\varphi^{v_1,u_1}=\varphi^{u_1, v_1}$. Therefore $S=R$ and $\psi_u$ and $\psi_v$ belong to the same set.

It remains to consider the case when $v_1$ and $u_1$ are adjacent. By Claim 1, the colourings $\varphi^{u_1}$ and $\varphi^{v_1}$ have terminal colourings $\psi_u'$ and $\psi_v'$ such that $|b(\psi_u')-b(\psi_v')|\le2$.

Since by the induction hypothesis all terminal colourings of $\varphi^{u_1}$ belong to the same class, $\psi_u=\varphi^{u_1,u_2,\ldots,u_z}$ and $\psi_u'$ belong to the same class, say $S\in\{L,H\}$. Similarly, all terminal colourings of $\varphi^{v_1}$ belong to the same class. Thus, $\psi_v=\varphi^{v_1,v_2,\ldots,v_k}$ and $\psi_v'$ belong to the same class, say $R\in\{L,H\}$. But the difference between the numbers of black vertices in different classes is at least 3 which implies that $\psi_u'$ and $\psi_v'$ are in the same class and in turn we have $R=S$. We conclude that $\psi_u$ and $\psi_v$ belong to the same class also in this case. This finishes the proof of Claim 2. 

\bigskip

\noindent\emph{Claim 3}. If two 2-colourings of $G$ differ at exactly one vertex, then all their terminal colourings belong to the same class.\\[1mm]
\noindent\emph{Proof of Claim 3}. If two 2-colourings differ only at a vertex $v$ with a neighbour $u$, then they coincide on $G-\{u,v\}$; Claim 1 gives terminal colourings whose black counts differ by at most two. If $v$ is isolated and the 2-colourings $\alpha$ and $\beta$ differ only at $v$, there exist terminal colourings $\alpha'$ of $\alpha$ and $\beta'$ of $\beta$ such that $|b(\alpha')-b(\beta')|=1$.
Thus, by Claim 2, we obtain the required statement.

\bigskip

Assume now that there are two terminal colourings $\psi_1$ and $\psi_2$ such that $b(\psi_1)=\ell$ and $b(\psi_2)=h$. Choose a sequence of 2-colourings of $G$ $\alpha_1, \alpha_2, \ldots, \alpha_k$ with $\alpha_1=\psi_1$ and $\alpha_k=\psi_2$  such that $\alpha_i$ differs from $\alpha_{i+1}$ in exactly one vertex for $i\in\{1,2,\ldots k-1\}$. 

Let the 2-colourings $\alpha_i$ and $\alpha_{i+1}$ differ at a vertex $v$. By Claim 3, all terminal colourings of $\alpha_i$ and $\alpha_{i+1}$ belong to the same class $S\in\{L,H\}$. But since this is true for every $i\in\{1,2,\ldots,k-1\}$, we have that $\psi_1$ and $\psi_2$ belong to the same class, which is a contradiction.

\end{proof}

\section{Conclusion} We have shown that in the black spectrum of any subcubic graph the difference between consecutive elements is at most two. However, computer experiments suggest that stronger properties hold for the spectrum.

\begin{conjecture}
Let $G$ be a connected cubic graph on $n$ vertices. Then the black spectrum of $G$ is an interval of integers possibly with $n/2$ deleted. Moreover, if $n/2$ is deleted, then $G$ has no perfect matching or is the Petersen graph.
\end{conjecture}

\section*{Acknowledgments}
We used AI tools to explore possible strategies for parts of the proof. We wrote the proof ourselves and subsequently used AI tools to polish the language and improve the readability of the manuscript.

This work was partially supported by the National Natural Science Foundation of China (Nos.
12471321, 12331013). 
The third author was partially supported by the grant VEGA~1/0173/25 of the Slovak Ministry of Education and by the grant No.~APVV-23-0076 of the Slovak Research and Development Agency.
This work was supported by the China Scholarship Council (CSC).


\begin{thebibliography}{99}
\interlinepenalty=10000

\bibitem{AGLMclaw}
M. Abreu, J. Goedgebeur, D. Labbate, and G. Mazzuoccolo,
``A Note on $2$-Bisections of Claw-Free Cubic Graphs,''
\emph{Discrete Applied Mathematics} \textbf{244} (2018): 214--217.
\url{https://doi.org/10.1016/j.dam.2018.03.016}.

\bibitem{AGLMisomorphic}
M. Abreu, J. Goedgebeur, D. Labbate, and G. Mazzuoccolo,
``Colourings of Cubic Graphs Inducing Isomorphic Monochromatic Subgraphs,''
\emph{Journal of Graph Theory} \textbf{92}, no.~4 (2019): 415--444.
\url{https://doi.org/10.1002/jgt.22462}.

\bibitem{BL}
A. Ban and N. Linial, ``Internal Partitions of Regular Graphs,''
\emph{Journal of Graph Theory} \textbf{83}, no.~1 (2016): 5--18.
\url{https://doi.org/10.1002/jgt.21909}.


\bibitem{DN}
M. DeVos and K. Nurse, ``On the Ban--Linial Conjecture,''
preprint (2025), arXiv:2512.18913.
\url{https://arxiv.org/abs/2512.18913}.

\bibitem{EMT}
L. Esperet, G. Mazzuoccolo, and M. Tarsi,
``Flows and Bisections in Cubic Graphs,''
\emph{Journal of Graph Theory} \textbf{86}, no.~2 (2017): 149--158.
\url{https://doi.org/10.1002/jgt.22118}.

\bibitem{LHLL}
X. Li, R.-X. Hao, Y. Luo, and S. Liu,
``Ban--Linial's Conjecture and Halin Snarks,''
\emph{Journal of Graph Theory} \textbf{113}, no.~3 (2026): 527--537.
\url{https://doi.org/10.1002/jgt.70080}.

\bibitem{LHLZ}
S. Liu, R.-X. Hao, R. Luo, and C.-Q. Zhang,
``A Note on $2$-Quasi-Bisection of Cubic Graphs With Oddness 2,''
\emph{Discrete Mathematics} \textbf{349}, no.~5 (2026): 114939.
\url{https://doi.org/10.1016/j.disc.2025.114939}.

\bibitem{MamleevShapko2026}
A. Mamleev and D. Shapko,
``Every Cubic Graph Admits a $2$-Quasi-Bisection", preprint (2026),
arXiv:2611.41176v1. \url{https://arxiv.org/abs/2611.41176v1}.

\bibitem{Zerafa}
J. P. Zerafa, ``Ban--Linial's Conjecture and Treelike Snarks,''
\emph{Journal of Graph Theory} \textbf{101}, no.~3 (2022): 511--520.
\url{https://doi.org/10.1002/jgt.22837}.

\end{thebibliography}
\end{document}